\documentclass[11pt,reqno]{amsart}

\usepackage[T1]{fontenc}
\usepackage{lmodern}
\usepackage{amsmath,amssymb,amsthm,mathtools, comment}
\usepackage[margin=1.0in]{geometry}
\usepackage[colorlinks=true,linkcolor=blue,citecolor=blue,urlcolor=blue]{hyperref}

\numberwithin{equation}{section}

\newtheorem{prop}{Proposition}
\newtheorem{lemma}[prop]{Lemma}

\newtheorem*{thm*}{Theorem}

\numberwithin{prop}{section}

\theoremstyle{definition}
\newtheorem{defn}[prop]{Definition}
\newtheorem*{defn*}{Definition}

\newtheorem*{ex*}{Example}
\newtheorem{rmk}[prop]{Remark}
\newtheorem{question}[prop]{Question}

\theoremstyle{plain}
\newtheorem{manualtheoreminner}{Theorem}
\newtheorem{manualquestion}{Question}

\newenvironment{manualtheorem}[1]{%
\renewcommand\themanualtheoreminner{#1}%
\manualtheoreminner
}{\endmanualtheoreminner}

\newcommand{\bC}{\mathbb{C}}
\newcommand{\bR}{\mathbb{R}}

\newcommand{\bD}{\mathbb D}
\newcommand{\cO}{\mathcal O}
\DeclareMathOperator{\Pic}{Pic}

\begin{document}

\title{On a question of Kobayashi}
\author{Ming Xiao}
\address{Department of Mathematics, University of California at San Diego, La Jolla, CA 92093, USA}
\email{{m3xiao@ucsd.edu}}
\thanks{The author is supported in part by NSF grant DMS-2554635.}
\date{}

\begin{abstract}
A classical theorem states that a domain in $\bC^n$ with a complete Bergman metric is holomorphically convex. Kobayashi asked whether the same holds for an arbitrary complex manifold. In this paper, we give a negative answer to his question by constructing, over every compact Riemann surface of genus at least five, a flat unit disk bundle with a complete Bergman metric on which every holomorphic function is constant. We further show that even weak pseudoconvexity does not follow from Bergman completeness. More precisely, inspired by our disk bundle construction and a classical construction of Hirzebruch, we glue together infinitely many bidisks to construct a complex surface whose Bergman metric is complete and which admits no continuous plurisubharmonic exhaustion function. Both constructions also yield counterexamples to Kobayashi's question in every higher dimension.
\end{abstract}

\maketitle

\section{Introduction}\label{Sec introduction}

A theorem of Bremermann \cite{Bre55} states that a bounded domain in $\bC^n$ with a complete Bergman metric is a domain of holomorphy and hence is holomorphically convex. Kobayashi \cite[pp.~279--280]{Kob59} observed that this result extends to arbitrary domains in Stein manifolds.

Kobayashi then asked whether every complex manifold with a complete Bergman metric is holomorphically convex (\cite[Problem~2, p.~156]{Kob60} and \cite[p.~512]{Kob62}). On a complex manifold, the Bergman metric is defined using square-integrable holomorphic forms of top degree, whereas holomorphic convexity is defined using global holomorphic functions (see their precise definitions in \S~\ref{Sec Bergman}). Since every Riemann surface is holomorphically convex, Kobayashi's question concerns only complex dimension at least two. In this paper, we give two different constructions of counterexamples to Kobayashi's question. Our first result is the following.

\begin{manualtheorem}{1}\label{Thm main}
Let $C$ be a compact connected Riemann surface of genus $g\geq 5$. There exists a holomorphic line bundle $L\in\Pic^0(C)$ with a flat Hermitian metric $h$ such that the unit disk bundle $D=\{v\in L^*:|v|_{h^*}<1\}$ of the dual bundle $(L^*,h^*)$ has a well-defined and complete Bergman metric and its Bergman space separates points. Moreover, every holomorphic function on $D$ is constant. In particular, $D$ is not holomorphically convex.
\end{manualtheorem}

Grauert \cite[pp.~379--380]{Gra63} considered the disk-bundle construction in Theorem~\ref{Thm main} over compact Riemann surfaces of arbitrary positive genus. His motivation was different from ours. He used this construction to give an example of a domain of meromorphy that is not a domain of holomorphy (see \cite[pp.~377 and~382]{Gra63}). In particular, he showed that every holomorphic function on such a disk bundle is constant if $L\in\Pic^0(C)$ is of infinite type (i.e., $L^m$ is holomorphically nontrivial for every $m\geq 1$). See Suzuki \cite[pp.~194--195]{Suz75} for an alternative proof of this fact. The main difficulty in our problem lies in choosing the line bundle so that the resulting disk bundle also has a well-defined and complete Bergman metric. It is here that the assumption $g\geq 5$ plays a crucial role.

Note that the disk bundle $D$ in Theorem~\ref{Thm main} is a relatively compact domain in $L^*$ with real-analytic Levi-flat boundary and admits a natural $S^1$-action by fiberwise rotations (see Remark~\ref{Rmk Levi flat}). 
By taking products of $D$ with polydisks, one readily obtains counterexamples to Kobayashi's question in every complex dimension $n\geq 2$. These examples, however, are all weakly pseudoconvex (see Remark~\ref{Rmk products}). Recall that a complex manifold is said to be \emph{weakly pseudoconvex} if it admits a smooth plurisubharmonic exhaustion function \cite[Ch.~I, Definition~6.13]{Dem}. Moreover, every holomorphically convex manifold is weakly pseudoconvex \cite[Ch.~I, Theorem~6.14]{Dem}.

It is then natural to ask whether a weaker conclusion still holds.

\begin{manualquestion}\label{Q weak}
If a complex manifold admits a complete Bergman metric, must it be weakly pseudoconvex?
\end{manualquestion}

Note that every Riemann surface is weakly pseudoconvex. Indeed, on a compact Riemann surface, any constant function is an exhaustion function. On the other hand, every noncompact Riemann surface is Stein and hence admits a smooth strictly plurisubharmonic exhaustion function. Thus the above question is of interest only in complex dimension at least two.

Our second result gives a negative answer to this question in every complex dimension $n\geq 2$. We refer the reader to \S~\ref{Sec Bergman} for the definitions of point separation by the Bergman space and Kobayashi's condition~\eqref{Eq condition C}.

\begin{manualtheorem}{2}\label{Thm weak}
For every $n\geq 2$, there exists a complex manifold $M$ of dimension $n$ with a well-defined and complete Bergman metric such that its Bergman space separates points and $M$ satisfies Kobayashi's condition~\eqref{Eq condition C}. Nevertheless, $M$ admits no continuous plurisubharmonic exhaustion function. In particular, $M$ is neither weakly pseudoconvex nor holomorphically convex.
\end{manualtheorem}

The two constructions in this paper are complementary and quite different in nature, both geometrically and analytically. In Theorem~\ref{Thm main}, we exploit the geometry of flat line bundles over compact Riemann surfaces to construct relatively compact domains with real-analytic Levi-flat boundary and no nonconstant holomorphic functions. In Theorem~\ref{Thm weak}, we glue together infinitely many bidisks to obtain a complex surface admitting no continuous plurisubharmonic exhaustion function. This surface can also be realized as a domain with real-analytic Levi-flat boundary (see Remark~\ref{Rmk ambient}). The domain, however, is not relatively compact in its natural ambient surface. Both constructions are explicit and geometrically transparent.

\noindent{\bf Ideas of the constructions and use of AI tools.}
The initial idea for the construction in Theorem~\ref{Thm main} was inspired by the author's joint work with Ebenfelt and Xu \cite[Theorem~2.2 and Proposition~2.3]{EXXB} and can be described as follows. Let $C$ be a compact Riemann surface with canonical bundle $K_C$, and let $L$ be a line bundle of degree zero over $C$ such that $L^m$ is holomorphically nontrivial for every $m\geq 1$. Equip $L$ with a flat Hermitian metric $h$ and consider the unit disk bundle $D$ of its dual $(L^*,h^*)$. Then $D$ admits only constant holomorphic functions (see Grauert \cite{Gra63} and Suzuki \cite{Suz75}) and, in particular, is not holomorphically convex. If one can choose $L$ so that both $L\otimes K_C$ and $L^2\otimes K_C$ are very ample, then the Bergman metric of $D$ is well defined. This observation uses the decomposition in \cite[Proposition~2.3 and Lemma~2.4]{EXXB}, which also holds in the flat bundle case. Another important observation is that the corresponding kernel formula in \cite[Theorem~2.2]{EXXB} can be used to verify Kobayashi's criterion for the completeness of the Bergman metric (see \S~\ref{Sec proofs}).

The author conceived the general approach described above. OpenAI's ChatGPT subsequently provided substantial assistance in finding a line bundle $L$ with the properties specified in \S~\ref{Sec bundle}, as well as minor assistance with the proof of Lemma~\ref{Lem continuity}.

The initial motivation for the construction in Theorem~\ref{Thm weak} came from the observation that the disk bundle $D$ in Theorem~\ref{Thm main} can itself be viewed as obtained by gluing together bidisks. Indeed, over each coordinate disk in $C$, a unitary flat frame identifies the corresponding portion of $D$ with a bidisk. This led the author to consider other ways of gluing together bidisks. ChatGPT then brought to the author's attention a classical construction of Hirzebruch \cite[\S~2.2, pp.~204--205]{Hir} in his study of the resolution of cusp singularities, which turned out to be a key starting point for our construction. 
In his construction, Hirzebruch glued together infinitely many copies of $\bC^2$. A key feature of the resulting complex surface is that it contains an infinite chain of compact rational curves whose union is closed and noncompact. The presence of such a chain immediately rules out the existence of a plurisubharmonic exhaustion function.
With further assistance from ChatGPT, the author adapted Hirzebruch's construction by gluing together infinitely many bidisks instead of copies of $\bC^2$. Moreover, while Hirzebruch glued along open subsets of $\bC^2$, we glue along the faces of the bidisks (see Remark~\ref{Rmk Hirzebruch} for more discussion).
The main point is then to carefully choose the gluing maps so that the resulting complex surface still contains such an infinite chain of compact rational curves and at the same time admits sufficiently many square-integrable holomorphic two-forms to verify Kobayashi's criteria for the existence and completeness of the Bergman metric (see \S~\ref{Sec surface}).

The author put considerable effort into writing out the proofs of both theorems clearly and in enough detail for graduate students to follow the arguments.

The paper is organized as follows. In \S~\ref{Sec preliminaries}, we recall some basic facts about the Bergman metric, state Kobayashi's questions and review the properties of flat line bundles that we use. In \S~\ref{Sec proofs}, we first establish some general results on the Bergman kernel and metric of disk bundles associated with flat line bundles over compact Riemann surfaces. We then apply these results to a suitably chosen line bundle $L$ to prove Theorem~\ref{Thm main}. Finally, in \S~\ref{Sec surface}, we give the second construction and prove Theorem~\ref{Thm weak}.

\noindent{\bf Acknowledgments.} The author thanks Peter Ebenfelt, Xiaojun Huang, Song-Ying Li, John Treuer, and Hang Xu for many inspiring discussions on related topics.

\section{Preliminaries}\label{Sec preliminaries}

\subsection{Bergman metrics and Kobayashi's questions}\label{Sec Bergman}
Let $M$ be a connected complex manifold of dimension $n$. Following Kobayashi \cite{Kob59}, we denote by $A^2_{(n,0)}(M)$ the Hilbert space of square-integrable holomorphic $n$-forms on $M$. We use the inner product
\begin{equation}\label{Eq inner product}
\langle\Phi,\Psi\rangle_M=i^{n^2}\int_M\Phi\wedge\overline{\Psi}.
\end{equation}
Let $\{\sigma_j\}$ be an orthonormal basis of $A^2_{(n,0)}(M)$. The Bergman kernel form of $M$ on the diagonal is given by
\[
K_M=\sum_j\sigma_j\wedge\overline{\sigma_j}.
\]
It is independent of the choice of the orthonormal basis. In local coordinates, write $\sigma_j=a_j(z)\,dz_1\wedge\cdots\wedge dz_n$. Then the local coefficient of $K_M$ is $\kappa_M(z)=\sum_j|a_j(z)|^2$. Wherever $K_M$ is nonzero, i.e., $\kappa_M(z)>0$, the form $\omega_M=i\partial\bar\partial\log\kappa_M$ is well defined. If $\omega_M$ is defined and positive definite everywhere on $M$, it is the K\"ahler form of the Bergman metric on $M$. In this case, we say that $M$ admits a \emph{well-defined Bergman metric}.

\begin{defn}\label{Def Bergman separation}
The Bergman space $A^2_{(n,0)}(M)$ is said to be \emph{base point free} if for every $p\in M$ some form in this space is nonzero at $p$. It \emph{separates holomorphic directions} if for every $p\in M$ and every nonzero $V\in T^{1,0}_pM$ there is a form vanishing at $p$ whose local coefficient has nonzero derivative along $V$ at $p$. It \emph{separates points} if for any two distinct points $p,q\in M$ there is a form in the space that vanishes at $p$ and is nonzero at $q$.
\end{defn}

The Bergman kernel form $K_M$ is nowhere zero precisely when the Bergman space is base point free. In this case, $\omega_M$ is everywhere positive definite precisely when the Bergman space separates holomorphic directions \cite[pp.~271--272]{Kob59}.

We next recall a sufficient condition for the completeness of the Bergman metric due to Kobayashi. For $\alpha\in A^2_{(n,0)}(M)$, set
\[
R_\alpha(p):=\frac{(\alpha\wedge\bar\alpha)(p)}{K_M(p)}
\]
at each point $p\in M$ where $K_M(p)\ne 0$. In local coordinates, $R_\alpha(p)=|a(p)|^2/\kappa_M(p)$, where $a$ is the local coefficient of $\alpha$. By the extremal property of the Bergman kernel, we have at every such point $p$
\begin{equation}\label{Eq extremal}
R_\alpha(p)\leq\|\alpha\|_M^2,\qquad \alpha\in A^2_{(n,0)}(M).
\end{equation}

\begin{prop}[Kobayashi {\cite[pp.~511--512]{Kob62}}]\label{Prop Kobayashi}
Let $M$ be a complex manifold with a well-defined Bergman metric. Suppose that for every sequence $(p_j)$ leaving every compact subset of $M$ and every $\alpha\in A^2_{(n,0)}(M)$, there exists a subsequence $(p_{j_\ell})$ such that
\begin{equation*}\tag{C}\label{Eq condition C}
R_\alpha(p_{j_\ell})\longrightarrow 0.
\end{equation*}
Then the Bergman metric of $M$ is complete.
\end{prop}

In fact, Kobayashi \cite[p.~512]{Kob62} showed that it suffices to verify condition~\eqref{Eq condition C} for $\alpha$ in a fixed dense subset of $A^2_{(n,0)}(M)$. He denoted this condition by \textup{(C$'$)}. 

In this paper, $\cO(M)$ denotes the space of holomorphic functions on $M$.
Recall that $M$ is \emph{holomorphically convex} if the holomorphic hull $\widehat E_M$ of every nonempty compact set $E\subset M$ is compact, where
\begin{equation}\label{Eq hull}
\widehat E_M=\{p\in M: |f(p)|\leq \sup_E|f|\ \text{for every }f\in\cO(M)\}.
\end{equation}
Kobayashi asked the following two questions (see \cite[Problems~2 and~3, p.~156]{Kob60} and  \cite[p.~512]{Kob62}).

\begin{question}\label{Q Kobayashi}
Let $M$ be a complex manifold with a well-defined Bergman metric.
\begin{enumerate}
\item\label{Q metric} If the Bergman metric of $M$ is complete, must $M$ be holomorphically convex?
\item\label{Q condition} If $M$ satisfies condition~\eqref{Eq condition C}, must $M$ be holomorphically convex?
\end{enumerate}
\end{question}

Note that both questions are of interest only in complex dimension $n\geq 2$, since every Riemann surface is holomorphically convex. Both constructions in this paper give negative answers to the above two questions in every complex dimension $n\geq 2$ (see the discussion at the end of \S~\ref{Sec main proofs} and Theorem~\ref{Thm weak}).

For results relating Bergman completeness to various notions of convexity, we refer the reader to \cite{Ohs93,DO95,BP98,Her99,JPZ00,Chen03,Chen13} and the references therein. This list is by no means exhaustive.

\subsection{Degree-zero line bundles and the Jacobian}\label{Sec Jacobian}
For the reader's convenience, we recall some basic facts about the Picard group and the Jacobian of a compact Riemann surface.
Let $C$ be a compact connected Riemann surface of genus $g$, and let $K_C$ denote its canonical bundle. The Picard group $\Pic(C)=H^1(C,\cO_C^*)$ consists of the isomorphism classes of holomorphic line bundles on $C$, with tensor product as the group operation. We write $T^m$ for the $m$th tensor power of a line bundle $T$. The exponential sequence $0\to\mathbb Z\to\cO_C\xrightarrow{\,f\mapsto e^{2\pi i f}\,}\cO_C^*\to 1$ induces the exact sequence
\begin{equation}\label{Eq Picard sequence}
H^1(C,\mathbb Z)\longrightarrow H^1(C,\cO_C)\xrightarrow{\,q\,}\Pic(C)\xrightarrow{\,c_1\,}H^2(C,\mathbb Z).
\end{equation}
Evaluation on the fundamental class identifies $H^2(C,\mathbb Z)$ with $\mathbb Z$ and sends $c_1(T)$ to $\deg T$. Thus the degree-zero bundles form the subgroup $\Pic^0(C)=\ker c_1$. Write $V=H^1(C,\cO_C)$ and let $\Lambda$ be the image of $H^1(C,\mathbb Z)$ in $V$. By \eqref{Eq Picard sequence}, $\Pic^0(C)\simeq V/\Lambda$.

It is well known that $\Lambda$ is a lattice in $V$. 
To see this, fix a K\"ahler metric on $C$. By the Dolbeault isomorphism and Hodge theory, we may identify $V$ with the space of harmonic $(0,1)$-forms, which has complex dimension $g$. Under this identification, the natural map $H^1(C,\bR)\to V$ is simply given by taking the $(0,1)$-part of a real harmonic one-form. This is a real-linear isomorphism with inverse $\beta\mapsto\beta+\bar\beta$. Taking periods over an integral basis of $H_1(C,\mathbb Z)$ identifies $H^1(C,\bR)$ with $\bR^{2g}$ and its subgroup $H^1(C,\mathbb Z)$ with $\mathbb Z^{2g}$. Thus $\Lambda$ is a full lattice in $V$.

Equip $J:=\Pic^0(C)$ with the complex structure of $V/\Lambda$. More explicitly, a sufficiently small ball $B$ about any $b_0\in V$ is disjoint from its translates by nonzero elements of $\Lambda$. The restriction $q|_B:B\to q(B)$ is a homeomorphism. Its inverse gives a complex coordinate chart on $q(B)$, and the changes of coordinates are locally translations by elements of $\Lambda$. With this structure, $J$ is a compact complex torus of dimension $g$, called the \emph{Jacobian} of $C$. For more details on the above discussion, we refer the reader to  \cite[Chapters~1 and~3]{Gun} and \cite[\S~19--21]{For}. 

Finally, recall that a line bundle $L\in\Pic(C)$ is of \emph{infinite type} if $L^m$ is holomorphically nontrivial for every $m\geq 1$.

\subsection{Unitary flat frames and characters}\label{Sec characters}
In this subsection, we recall some basic facts about flat Hermitian metrics and unitary characters associated with line bundles in $J$. For more details, we refer the reader to \cite[\S\S~3.2--3.5]{Gun}.
Let $T\in J$ and choose a harmonic $(0,1)$-form $\beta$ whose class $[\beta]\in V$ satisfies $q([\beta])=T$. Set $\alpha=\beta+\bar\beta$. Since $\alpha$ is real and closed, on each simply connected coordinate neighborhood $U_i$ there is a real-valued function $u_i$ with $du_i=\alpha$. Then $\bar\partial u_i=\beta$, and $u_i-u_j$ is constant on each connected component of $U_i\cap U_j$. Under the Dolbeault--\v{C}ech correspondence, these differences represent the class $[\beta]$. Taking exponentiation, we get a cocycle $g_{ij}=e^{2\pi i(u_i-u_j)}$ representing $T$. We may choose local holomorphic frames $e_i$ with $e_j=g_{ij}e_i$ on $U_i\cap U_j$. Note the transition functions $g_{ij}$ are locally constant and take values in $U(1)$.

Recall that a Hermitian metric $h$ on $T$ is said to be \emph{flat} if its Chern curvature vanishes, i.e., $\partial\bar\partial\log|e|_h^2=0$ for any local holomorphic frame $e$. In our case, since $|g_{ij}|=1$, we can simply define a flat Hermitian metric $h$ on $T$ by taking $|e_i|_h=1$ on each $U_i$. We call a local holomorphic frame of norm one a \emph{unitary flat frame}. Note that $h$ is unique up to multiplication by a positive constant. Indeed, if $h'$ is another flat Hermitian metric on $T$, then $\log(h'/h)$ is a harmonic function on $C$ and hence is constant.

We next recall how to associate a unitary character to $T$. Fix $p_0\in C$. Here by a unitary character we mean a homomorphism $\chi:\pi_1(C,p_0)\to U(1)$. For the closed real one-form $\alpha$ associated to $T$ as above, we set
$\chi_T(\gamma)=\exp\left(2\pi i\int_\gamma\alpha\right).$
Since $\alpha$ is closed, the integral depends only on the homotopy class of the loop $\gamma$. It is then clear that $\chi_T$ is a unitary character. Note also that a different choice of the lift of $T$ in $V$ changes $\alpha$ by a form with integral periods and thus leaves $\chi_T$ unchanged.

Let $\rho:\widetilde C\to C$ be the universal covering map and identify $\pi_1(C,p_0)$ with its deck transformation group. We can then identify $T$ with the quotient of $\widetilde C\times\bC$ by the equivalence relation $(x,w)\sim(\gamma x,\chi_T(\gamma)w)$, where $\gamma\in\pi_1(C,p_0)$. To see this, choose a real-valued function $u$ on $\widetilde C$ such that $du=\rho^*\alpha$. On each $U_i$, pick a local inverse $\sigma_i$ of $\rho$ and take $u_i=u\circ\sigma_i$. Note that on each connected component of $U_i\cap U_j$, we have $\sigma_j=\gamma\circ\sigma_i$ for some deck transformation $\gamma$. Since $u(\gamma x)-u(x)=\int_\gamma\alpha$, it follows that $u_j-u_i=\int_\gamma\alpha$ on this component.
Writing $[x,w]$ for the equivalence class of $(x,w)$ under the relation $\sim$, the local frames $e_i(z)=[\sigma_i(z),1]$ satisfy
\begin{equation}\label{Eq deck frames}
e_j(z)=[\gamma\sigma_i(z),1]=[\sigma_i(z),\chi_T(\gamma)^{-1}]=\chi_T(\gamma)^{-1}e_i(z).
\end{equation}
Thus $e_j=e^{2\pi i(u_i-u_j)}e_i$, as required.

Choose loops $\gamma_1,\ldots,\gamma_{2g}$ based at $p_0$ whose homology classes form an integral basis of $H_1(C,\mathbb Z)$. Recall that the periods of $\alpha$ along these loops, taken modulo $\mathbb Z$, give real coordinates for $J\simeq(\bR/\mathbb Z)^{2g}$. By the definition of $\chi_T$, the map $T\mapsto(\chi_T(\gamma_1),\ldots,\chi_T(\gamma_{2g}))$ is therefore a homeomorphism from $J$ onto $U(1)^{2g}$. In particular, $T_j\to T_0$ in $J$ if and only if $\chi_{T_j}(\gamma_\ell)\to\chi_{T_0}(\gamma_\ell)$ for each $\ell=1,\ldots,2g$. Now for any $\gamma\in\pi_1(C,p_0)$, write $[\gamma]=\sum_{\ell=1}^{2g}n_\ell[\gamma_\ell]$. Then $\chi_T(\gamma)=\prod_{\ell=1}^{2g}\chi_T(\gamma_\ell)^{n_\ell}$. It follows that
\begin{equation}\label{Eq character convergence}
T_j\to T_0 \text{ in }J
\quad\Longleftrightarrow\quad
\chi_{T_j}(\gamma)\to\chi_{T_0}(\gamma)\ \text{for every }\gamma\in\pi_1(C,p_0).
\end{equation}
We will use \eqref{Eq deck frames} and \eqref{Eq character convergence} in the proof of Lemma~\ref{Lem continuity}.

We also recall that $H^0(C,T)=0$ for every holomorphically nontrivial $T\in J$. Indeed, the zero divisor of a nonzero holomorphic section would be effective of degree $\deg T=0$. The section would then be nowhere zero and would trivialize $T$.

\section{The first construction and proof of Theorem~\ref{Thm main}}\label{Sec proofs}

In \S\S~\ref{Sec kernel}--\ref{Sec complete}, let $C$ be a compact connected Riemann surface of arbitrary genus $g$ and let $L\in J=\Pic^0(C)$ be equipped with a flat Hermitian metric $h$. Denote by $\pi:L^*\to C$ the natural projection. Write $D=\{v\in L^*:|v|_{h^*}<1\}$ for the disk bundle and $S=\{v\in L^*:|v|_{h^*}=1\}$ for its boundary.

If $e$ is a unitary flat frame of $L$ over a coordinate disk $U$, we write $v=\xi e^*(z)$. This identifies $D\cap\pi^{-1}(U)$ with $U\times\bD$, where $\bD$ is the unit disk in $\bC$. If $e'=te$ on an overlap of two such disks, then $(e')^*=t^{-1}e^*$ and hence $\xi'=t\xi$, where $|t|=1$ and $t$ is locally constant. Note that $D$ is noncompact.

\subsection{The Bergman kernel of the disk bundle}\label{Sec kernel}

We equip $A^2_{(2,0)}(D)$ with the inner product \eqref{Eq inner product}. To express $K_D$ in terms of holomorphic sections on $C$, we first fix a K\"ahler metric $\omega_C$ on $C$. Denote by $dV$ its volume form and by $H$ the induced Hermitian metric on $K_C$. If we write $dV=\lambda(z)\,dA(z)$ in a local coordinate $z$, where $dA$ denotes Euclidean area, then $|dz|_H^2=\lambda^{-1}$.
For a unitary flat line bundle $(T,h_T)$, equip $H^0(C,T\otimes K_C)$ with the $L^2$ inner product induced by $h_T\otimes H$ and $dV$. In a unitary flat frame $e_T$ of $T$, a section $s=a(z)e_T\otimes dz$ satisfies $|s|_{h_T\otimes H}^2\,dV=|a(z)|^2\,dA(z)$.

Let $s_1,\ldots,s_d$ be an orthonormal basis of $H^0(C,T\otimes K_C)$. Then its Bergman kernel function is given by
\begin{equation}\label{Eq twisted kernel}
\mathcal B_T(p)=\sum_{\nu=1}^{d}|s_\nu(p)|_{h_T\otimes H}^2,\qquad p\in C,
\end{equation}
and it is independent of the choice of the orthonormal basis. 
We will call $\mathcal B_T$ the canonically twisted  Bergman kernel function of $T$.
For $T=L^k$ with metric $h^k$, we also write $\mathcal B_k:=\mathcal B_{L^k}$.

Ebenfelt--Xiao--Xu \cite[Theorem~2.2]{EXXB} express $K_D$ in terms of these canonically twisted Bergman kernel functions under the assumption that $L$ is positive. However, their proof of the kernel formula does not use the positivity of $L$. In particular, the orthogonal decomposition and the identification of its summands in \cite[Proposition~2.3 and Lemma~2.4]{EXXB} still apply in our setting, where $L$ is flat and $\omega_C$ is an arbitrary K\"ahler metric on $C$. For the reader's convenience, we state the result in Proposition~\ref{Prop kernel} below and sketch its proof. In unitary flat coordinates on $L^*$, put $\Theta=4\,dV\wedge dA(\xi)$. This defines a smooth positive $(2,2)$-form on $L^*$, since changes of fiber coordinate are locally constant rotations. In local coordinates, $\Theta=\lambda\,dz\wedge d\xi\wedge d\bar z\wedge d\bar\xi$.

\begin{prop}\label{Prop kernel}
For $\theta\in\bR$, let $r_\theta:D\to D$ be the fiber rotation given by $r_\theta(v)=e^{i\theta}v$. For each integer $k\geq 1$, set
\[
\mathcal H_k=\{\alpha\in A^2_{(2,0)}(D):r_\theta^*\alpha=e^{ik\theta}\alpha\text{ for every }\theta\in\bR\}.
\]
Then $\mathcal H_k$ is unitarily isomorphic to $H^0(C,L^k\otimes K_C)$, and we have the orthogonal decomposition
\begin{equation}\label{Eq decomposition}
A^2_{(2,0)}(D)=\bigoplus_{k=1}^{\infty}\mathcal H_k.
\end{equation}
Moreover, the Bergman kernel of $D$ is given by
\begin{equation}\label{Eq kernel}
\frac{K_D}{\Theta}(v)=\frac{1}{4\pi}\sum_{k=1}^{\infty} k\,\mathcal B_k(\pi(v))\,|v|_{h^*}^{2(k-1)},\qquad v\in D.
\end{equation}
\end{prop}

\begin{proof}
Let $\alpha\in A^2_{(2,0)}(D)$. In the local coordinates $(z,\xi)$ associated with a unitary flat frame $e$ of $L$, we write $\alpha=F(z,\xi)\,dz\wedge d\xi$. Expanding $F$ in the fiber variable $\xi$, we obtain
\[
F(z,\xi)=\sum_{k\geq 1}a_k(z)\xi^{k-1}.
\]
In another such coordinate system $(z',\xi')$, write $\alpha=\sum_{k\geq 1}\widetilde a_k(z')(\xi')^{k-1}\,dz'\wedge d\xi'$. Recall that on the overlap, the two frames are related by $e'=te$, where $|t|=1$ and $t$ is locally constant. We thus have $\xi'=t\xi$ and $d\xi'=t\,d\xi$.
Comparing the coefficients of $\xi^{k-1}$ in the two expressions for $\alpha$, we obtain $\widetilde a_k(z')\,dz'=t^{-k}a_k(z)\,dz$. It then follows that the local sections $a_k e^{\otimes k}\otimes dz$ glue together to define a global holomorphic section $s_k$ of $L^k\otimes K_C$.

Conversely, for each $k\geq 1$, we define a linear map $I_k:H^0(C,L^k\otimes K_C)\longrightarrow \mathcal H_k$ as follows. Let $s\in H^0(C,L^k\otimes K_C)$ be given locally by $s=a(z)e^{\otimes k}\otimes dz$. We set
\[
I_k(s)=a(z)\xi^{k-1}\,dz\wedge d\xi.
\]

By the transformation rule derived above, one easily verifies that $I_k(s)$ is a globally well-defined holomorphic two-form on $L^*$. It is also square-integrable on $D$ since $\overline D$ is compact. Moreover, a direct computation gives $r_\theta^*I_k(s)=e^{ik\theta}I_k(s)$, so $I_k(s)\in\mathcal H_k$. For the form $\alpha$ considered above, comparing the coefficients of $\xi^{j-1}$ in $r_\theta^*\alpha$ and $e^{ik\theta}\alpha$ for all $\theta\in\bR$, we see that $\alpha\in\mathcal H_k$ if and only if $a_j\equiv 0$ for every $j\ne k$. In this case, $\alpha=I_k(s_k)$, where $s_k$ is the section obtained above from $a_k$. This proves that $I_k$ is surjective.

We next compute the norm of $\alpha$ using the above expansion in the fiber variable. 
For $0<r<1$, by the orthogonality of monomials on the disk $|\xi|<r$, we have
\begin{equation}\label{Eq fiber integral}
\left(\int_{|\xi|<r}|F(z,\xi)|^2\,dA(\xi)\right)dA(z)
=\pi\sum_{k=1}^{\infty}\frac{r^{2k}}{k}|a_k(z)|^2\,dA(z).
\end{equation}
Note that both sides of \eqref{Eq fiber integral} are globally well-defined $(1,1)$-forms on $C$, since $|a_k(z)|^2\,dA(z)=|s_k|_{h^k\otimes H}^2\,dV$. Set $D_r=\{v\in L^*:|v|_{h^*}<r\}$. Integrating both sides of \eqref{Eq fiber integral} over $C$ and using the identity $\alpha\wedge\bar\alpha=4|F|^2\,dA(z)\wedge dA(\xi)$, we obtain
\begin{equation}\label{Eq norm r}
\int_{D_r}\alpha\wedge\bar\alpha
=4\pi\sum_{k=1}^{\infty}\frac{r^{2k}}{k}\,\|s_k\|_{L^2(C)}^2.
\end{equation}
Letting $r\to 1^-$ in \eqref{Eq norm r} and applying the monotone convergence theorem, we obtain
\begin{equation}\label{Eq norm}
\|\alpha\|_D^2=4\pi\sum_{k=1}^{\infty}\frac{1}{k}\,\|s_k\|_{L^2(C)}^2.
\end{equation}
In particular, $\|I_k(s)\|_D^2=(4\pi/k)\|s\|_{L^2(C)}^2$ for every $s\in H^0(C,L^k\otimes K_C)$. Thus the map $\sqrt{k/(4\pi)}\,I_k$ is a unitary isomorphism from $H^0(C,L^k\otimes K_C)$ onto $\mathcal H_k$. The orthogonality of the monomials also shows that $\mathcal H_j$ and $\mathcal H_k$ are orthogonal whenever $j\ne k$. Finally, by \eqref{Eq norm}, the partial sums $\sum_{k=1}^N I_k(s_k)$ converge to $\alpha$ in $A^2_{(2,0)}(D)$. This proves the asserted orthogonal decomposition \eqref{Eq decomposition}.

For each $k\geq 1$, choose an orthonormal basis $\{s_{k,\nu}\}_\nu$ of $H^0(C,L^k\otimes K_C)$. It follows from the above that
\[
\left\{\sqrt{\frac{k}{4\pi}}\,I_k(s_{k,\nu})\right\}_{k,\nu}
\]
forms an orthonormal basis of $A^2_{(2,0)}(D)$. Writing $s_{k,\nu}=a_{k,\nu}(z)e^{\otimes k}\otimes dz$, we obtain
\[
\frac{K_D}{\Theta}(v)
=\frac{1}{4\pi}\sum_{k=1}^{\infty}k\left(\lambda(z)^{-1}\sum_\nu|a_{k,\nu}(z)|^2\right)|\xi|^{2(k-1)}.
\]
Since $\mathcal B_k(z)=\lambda(z)^{-1}\sum_\nu|a_{k,\nu}(z)|^2$ by \eqref{Eq twisted kernel} and $|\xi|=|v|_{h^*}$, this gives \eqref{Eq kernel}.
\end{proof}

\subsection{Positivity of the Bergman metric and point separation}\label{Sec positivity}
In this subsection, we prove the following proposition.

\begin{prop}\label{Prop positive}
Assume that $L\otimes K_C$ is very ample and $L^2\otimes K_C$ is base point free. Then the Bergman metric of $D$ is well defined and its Bergman space separates points.
\end{prop}

\begin{proof}
Fix any $v\in D$ and write $p=\pi(v)$. Since both $L\otimes K_C$ and $L^2\otimes K_C$ are base point free, we can pick sections $s_0$ and $s_1$ of these two bundles, respectively, both nonzero at $p$. As before, let $z$ be a local coordinate near $p$ and $e$ a unitary flat frame of $L$. Write locally $s_0=a_0(z)e\otimes dz$ and $s_1=a_1(z)e^{\otimes 2}\otimes dz$.
Then $I_1(s_0)=a_0(z)dz\wedge d\xi$ and $I_2(s_1)=a_1(z)\xi dz\wedge d\xi$. In particular, $I_1(s_0)$ is nonzero at $v$. This proves $K_D$ is nowhere zero.

We next verify that $A^2_{(2,0)}(D)$ separates holomorphic directions at $v$. For that, fix a nonzero vector $V\in T^{1,0}_vD$ and write $\widehat V:=d\pi_v(V)$. We first assume $\widehat V\ne 0$. Since $L\otimes K_C$ is very ample, we can find a section $s$ of $L\otimes K_C$ vanishing at $p$ whose local coefficient has nonzero derivative along $\widehat V$ at $p$. It then follows immediately from the definition of $I_1$ that $I_1(s)$ vanishes at $v$ and its local coefficient has nonzero derivative along $V$.

We next assume $\widehat V=0$, i.e., $V$ points in the $\xi$-direction. Since $I_1(s_0)$ is nonzero at $v$, we can choose a constant $c\in\bC$ such that the holomorphic two-form $\eta:=I_2(s_1)-cI_1(s_0)$ vanishes at $v$. Note that the local coefficient of $\eta$ is $a_1(z)\xi-ca_0(z)$. Since $a_1(p)\ne 0$ and $V$ points in the $\xi$-direction, its derivative along $V$ at $v$ is nonzero. By Kobayashi's criterion recalled in \S~\ref{Sec Bergman}, the Bergman metric of $D$ is well defined.

Finally, let $w\in D$ be any point different from $v$. If $\pi(w)=p$, then the above form $\eta$ already separates $v$ and $w$. Otherwise, by the very ampleness of $L\otimes K_C$, we can find a section $s$ vanishing at $p$ but nonzero at $\pi(w)$. Clearly $I_1(s)$ separates $v$ and $w$. This finishes the proof.
\end{proof}

\subsection{Completeness of the Bergman metric}\label{Sec complete}

In this subsection, we show that the Bergman metric of $D$ is complete whenever it is well defined. To use the higher powers of $L$ in \eqref{Eq kernel}, we first show that $\mathcal B_T$ varies continuously near any nontrivial $T_0\in J$.

\begin{lemma}\label{Lem continuity}
If $T_0\in J$ is holomorphically nontrivial, then $\mathcal B_T\to\mathcal B_{T_0}$ uniformly on $C$ as $T\to T_0$ in $J$.
\end{lemma}

\begin{proof}
Choose a neighborhood $\mathcal U_0$ of $T_0$ in $J$ disjoint from the trivial bundle. For $T\in\mathcal U_0$, as shown at the end of \S~\ref{Sec characters}, we have $H^0(C,T^{-1})=0$. Applying the Riemann--Roch formula to $T^{-1}$, we obtain $\dim H^0(C,T\otimes K_C)=g-1$. Write $d=g-1$ and take a sequence $T_j\to T_0$. Discarding finitely many terms, we may assume $T_j\in \mathcal U_0$ for every $j$. We use the flat Hermitian metrics for all $T \in J$ discussed in \S~\ref{Sec characters}. Note that $\mathcal B_T$ is independent of the choice of the flat Hermitian metric on $T$. Indeed, recall from \S~\ref{Sec characters} that any two such metrics differ by a positive constant factor. Multiplying the metric by a positive constant changes both the pointwise norm and the $L^2$ norm by the same factor and thus leaves $\mathcal B_T$ unchanged.

We now prove the uniform convergence of $\{\mathcal B_{T_j}\}$ to $\mathcal B_{T_0}$ on $C$. For that,
it suffices to show that every subsequence of $\{\mathcal B_{T_j}\}$ admits a further subsequence converging uniformly to $\mathcal B_{T_0}$ on $C$. We thus start with an arbitrary subsequence of $\{T_j\}$, still denoted by $\{T_j\}$ for simplicity.
For each $j\geq 1$, pick an orthonormal basis $s_{j,1},\ldots,s_{j,d}$ of $H^0(C,T_j\otimes K_C)$. Let $\{U_i\}$ be a finite open cover of $C$ by coordinate disks such that each $U_i\Subset V_i$ for some simply connected coordinate neighborhood $V_i$ with coordinate $z_i$.
As in \S~\ref{Sec characters}, fix on each $V_i$ a local inverse $\sigma_i$ of the universal covering map $\rho$. Then for any $T\in J$, we can take $e_{T,i}(z)=[\sigma_i(z),1]$ as a unitary flat frame of $T$ over $V_i$. Recall that on each connected component of $V_i\cap V_k$, we have $\sigma_k=\gamma\circ\sigma_i$ for some deck transformation $\gamma$. Note in particular that $\gamma$ is independent of $T$. By \eqref{Eq deck frames}, we have $e_{T,k}=\chi_T(\gamma)^{-1}e_{T,i}$ on this component.

Write $s_{j,\nu}=a_{j,\nu,i}\,e_{T_j,i}\otimes dz_i$ on $V_i$. Since $e_{T_j,i}$ is a unitary frame, we have $\int_{V_i}|a_{j,\nu,i}|^2\,dA(z_i)\leq\|s_{j,\nu}\|_{L^2(C)}^2=1$. It then follows from the submean inequality that for each fixed $i$ and $\nu$, the sequence $\{a_{j,\nu,i}\}_{j\geq 1}$ is uniformly bounded on compact subsets of $V_i$. Since there are only finitely many pairs $(i,\nu)$, by Montel's theorem, we can assume, after passing to a further subsequence, that $a_{j,\nu,i}$ converges uniformly on compact subsets of $V_i$ to some holomorphic function $a_{0,\nu,i}$ for all $i$ and $\nu$.

We next show that for each $\nu$, the local sections $a_{0,\nu,i}\,e_{T_0,i}\otimes dz_i$ glue together to define a global holomorphic section $s_{0,\nu}$ of $T_0\otimes K_C$. Indeed, on each connected component of $V_i\cap V_k$, comparing the two local expressions for $s_{j,\nu}$, we obtain $a_{j,\nu,i}\,dz_i=\chi_{T_j}(\gamma)^{-1}a_{j,\nu,k}\,dz_k$, where $\gamma$ is as above. Letting $j\to\infty$ and making use of \eqref{Eq character convergence}, we obtain $a_{0,\nu,i}\,dz_i=\chi_{T_0}(\gamma)^{-1}a_{0,\nu,k}\,dz_k$, as desired.

We now verify that $s_{0,1},\ldots,s_{0,d}$ are orthonormal. For that, pick a partition of unity $\{\eta_i\}$ subordinate to $\{U_i\}$. Since $a_{j,\nu,i}\to a_{0,\nu,i}$ uniformly on $\overline{U_i}$, we have
\begin{equation}\label{Eq limiting inner product}
\langle s_{0,\nu},s_{0,\mu}\rangle
=\sum_i\int_{U_i}\eta_i\,a_{0,\nu,i}\overline{a_{0,\mu,i}}\,dA(z_i)
=\lim_{j\to\infty}\langle s_{j,\nu},s_{j,\mu}\rangle
=\delta_{\nu\mu}.
\end{equation}
Since $\dim H^0(C,T_0\otimes K_C)=d$, it follows that $s_{0,1},\ldots,s_{0,d}$ form an orthonormal basis of $H^0(C,T_0\otimes K_C)$. In particular, by \eqref{Eq twisted kernel}, we have $\mathcal B_{T_0}=|dz_i|_H^2\sum_{\nu=1}^d|a_{0,\nu,i}|^2$ on $V_i$. Thus along the above further subsequence, $\mathcal B_{T_j}=|dz_i|_H^2\sum_{\nu=1}^d|a_{j,\nu,i}|^2$ converges uniformly to $\mathcal B_{T_0}$ on each $\overline{U_i}$ and hence on $C$, as the cover is finite. Since the initial subsequence was arbitrarily chosen, this proves the desired uniform convergence.
\end{proof}

\begin{prop}\label{Prop complete}
Let $(L,h)$ be a unitary flat holomorphic line bundle over a compact Riemann surface $C$, and let $D$ be the unit disk bundle of its dual $(L^*,h^*)$. If the Bergman metric of $D$ is well defined, then $D$ satisfies Kobayashi's condition~\eqref{Eq condition C} and its Bergman metric is complete.
\end{prop}

\begin{proof}
Since the Bergman metric of $D$ is well defined, $K_D$ is nowhere zero. Fix any $p\in C$. Evaluating \eqref{Eq kernel} at the zero vector $0_p$ in the fiber over $p$, we obtain $(K_D/\Theta)(0_p)=\mathcal B_L(p)/(4\pi)>0$, since only the term with $k=1$ survives (recall that $\mathcal B_1=\mathcal B_L$). By compactness, $\mathcal B_L$ has a positive minimum on $C$.

We next choose integers $k_j\to\infty$ with $L^{k_j}\to L$ in $J$. To do this, we use the compactness of $J$ to choose a convergent subsequence $\{L^{n_j}\}$ of the sequence of positive powers of $L$. Passing to a further subsequence, we may arrange that $n_{j+1}-n_j\to\infty$. Then $L^{n_{j+1}-n_j}=L^{n_{j+1}}\otimes(L^{n_j})^{-1}$ tends to the trivial bundle. Taking $k_j=n_{j+1}-n_j+1$ gives the desired sequence.

If $L$ is holomorphically nontrivial, Lemma~\ref{Lem continuity} gives $\mathcal B_{k_j}\to\mathcal B_L$ uniformly on $C$. If $L$ is holomorphically trivial, the same conclusion holds since $\mathcal B_k=\mathcal B_L$ for every $k\geq 1$. Since $\mathcal B_L$ has a positive minimum, there is a constant $c>0$ such that $\mathcal B_{k_j}\geq c$ on $C$ for all sufficiently large $j$. Keeping only the term of index $k_j$ on the right-hand side of \eqref{Eq kernel}, we obtain
\begin{equation}\label{Eq kernel lower bound}
\frac{K_D}{\Theta}(v)\geq \frac{c k_j}{4\pi}\,|v|_{h^*}^{2(k_j-1)},\qquad v\in D.
\end{equation}
Given any $A>0$, we first pick $j$ sufficiently large so that $c k_j/(4\pi)>2A$. Now with this $j$ fixed, we have $|v|_{h^*}^{2(k_j-1)}>1/2$ whenever $|v|_{h^*}$ is sufficiently close to one. It then follows from \eqref{Eq kernel lower bound} that $K_D/\Theta>A$ for all such $v$. This proves $K_D/\Theta\to\infty$ uniformly as $|v|_{h^*}\to 1$.

Now let $\{v_j\}$ be any sequence in $D$ leaving every compact subset of $D$. Note that $|v_j|_{h^*}\to 1$ by the compactness of $C$.
We first consider the case when $\alpha$ is a finite sum of forms $I_k(s_k): \alpha=\sum_{k=1}^N I_k(s_k)$ for some $N\geq 1$, where $s_k\in H^0(C,L^k\otimes K_C)$.
Since each $I_k(s_k)$ extends holomorphically to $L^*$, so does $\alpha$. Thus $(\alpha\wedge\bar\alpha)/\Theta$ is bounded on the compact set $\overline D$. Now dividing $(\alpha\wedge\bar\alpha)/\Theta$ by $K_D/\Theta$, we obtain $R_\alpha(v_j)\to 0$.

We next verify Kobayashi's condition~\eqref{Eq condition C} for an arbitrary $\beta\in A^2_{(2,0)}(D)$. For that, fix any $\varepsilon>0$. By the orthogonal decomposition \eqref{Eq decomposition}, we can find a finite sum $\alpha$ as above such that $\|\beta-\alpha\|_D<\varepsilon$. By the triangle inequality and \eqref{Eq extremal}, we obtain
\[
R_\beta(v_j)^{1/2}\leq R_\alpha(v_j)^{1/2}+R_{\beta-\alpha}(v_j)^{1/2}
\leq R_\alpha(v_j)^{1/2}+\varepsilon.
\]
Letting $j\to\infty$ and then letting $\varepsilon\to 0$ yields $R_\beta(v_j)\to 0$. Thus $D$ satisfies condition~\eqref{Eq condition C}. By Kobayashi's criterion~(Proposition~\ref{Prop Kobayashi}), its Bergman metric is complete.
\end{proof}

\subsection{The choice of the line bundle}\label{Sec bundle}

We now assume that $g\geq 5$. To construct the disk bundle in Theorem~\ref{Thm main}, we choose a degree-zero line bundle with the following properties.

\begin{lemma}\label{Lem choice}
There exists $L\in J$ of infinite type such that  $L\otimes K_C$ and $L^2\otimes K_C$ are very ample.
\end{lemma}

\begin{proof}
It is well known that a general line bundle of degree $d\geq g+3$ on a compact Riemann surface of genus $g$ is very ample (see \cite[Theorem~8.5(5)]{Eis}). Since $g\geq 5$, we have $\deg K_C=2g-2\geq g+3$. Moreover, tensoring with $K_C$ gives an isomorphism from $J=\Pic^0(C)$ onto $\Pic^{2g-2}(C)$, the space of holomorphic line bundles of degree $2g-2$ on $C$. Thus there exists a Zariski open dense subset $U\subset J$ such that $T\otimes K_C$ is very ample for every $T\in U$. In particular, $U$ is open and dense in the usual topology of $J$.

For each $m\geq 1$, let $\mu_m:J\to J$ be the map $T\mapsto T^m$. On $J=V/\Lambda$, this map is induced by $b\mapsto mb$ on $V$. In particular, $\mu_2$ is locally biholomorphic, so $\mu_2^{-1}(U)$ is also open and dense in $J$. Moreover, $\ker\mu_m=(\tfrac1m\Lambda)/\Lambda$ is finite for each $m$, so the union of these kernels over $m\geq 1$ is countable. Since $U\cap\mu_2^{-1}(U)$ is still open and dense in $J$, we can choose $L\in U\cap\mu_2^{-1}(U)$ outside $\bigcup_{m\geq 1}\ker\mu_m$. Then both $L\otimes K_C$ and $L^2\otimes K_C$ are very ample, and $L^m$ is holomorphically nontrivial for every $m\geq 1$. This proves the lemma.
\end{proof}

Fix $L$ as in Lemma~\ref{Lem choice}, and choose a flat Hermitian metric $h$ on $L$ as in \S~\ref{Sec characters}.

Grauert \cite[pp.~379--380]{Gra63} proved the following result, and Suzuki \cite[pp.~194--195]{Suz75} later gave an alternative proof. Here we include a proof for the sake of completeness.

\begin{prop}\label{Prop functions}
Every holomorphic function on $D$ is constant, i.e., $\cO(D)=\bC$. Consequently, $D$ is not holomorphically convex.
\end{prop}

\begin{proof}
Let $f\in\cO(D)$. In the local coordinates $(z,\xi)$ associated with a unitary flat frame $e$ of $L$ over a coordinate disk $U$, we expand $f$ in the fiber variable $\xi$ and write $f(z,\xi)=\sum_{m\geq 0}b_m(z)\xi^m$, where $b_m\in\cO(U)$. Note that under the change of frame $e'=te$, we have $\xi'=t\xi$, so the coefficient of $(\xi')^m$ is $t^{-m}b_m(z)$. It follows that the local sections $b_m e^{\otimes m}$ glue together to define a global holomorphic section of $L^m$. However, by the choice of $L$ (Lemma~\ref{Lem choice}), $L^m$ is a nontrivial line bundle of degree zero for each $m\geq 1$. By the discussion at the end of \S~\ref{Sec characters}, we thus have $H^0(C,L^m)=0$ and hence $b_m\equiv 0$ for all $m\geq 1$. On the other hand, the constant term $b_0(z)=f(z,0)$ represents the restriction of $f$ to the zero section $C$ and hence is constant by the compactness of $C$. We conclude that $\cO(D)=\bC$. Now by \eqref{Eq hull}, the holomorphic hull of any point of $D$ is the whole of $D$. Since $D$ is noncompact, the last assertion follows.
\end{proof}

\begin{rmk}\label{Rmk Levi flat}
Note that $D$ is a relatively compact domain in $L^*$. Recall that the fiberwise rotations $r_\theta$ introduced in Proposition~\ref{Prop kernel} define a natural $S^1$-action on $D$. Since in the above local coordinates $S$ is given by $|\xi|=1$, it is real analytic and Levi flat. Moreover, $D$ is weakly pseudoconvex. Indeed, the function
\[
\psi(v)=-\log(1-|v|_{h^*}^2)
\]
is a smooth exhaustion function on $D$ by the compactness of $C$. In the above local coordinates, $\psi(v)=-\log(1-|\xi|^2)$ and hence $\psi$ is plurisubharmonic. The weak pseudoconvexity of $D$ also follows from a more general result of Diederich and Ohsawa \cite[Theorem~1, p.~820]{DO85}.
\end{rmk}

\subsection{Proof of Theorem~\ref{Thm main}}\label{Sec main proofs}

We keep the notation and assumptions of \S~\ref{Sec bundle}. In particular, $g\geq 5$, $L$ is chosen as in Lemma~\ref{Lem choice}, and $D$ is the corresponding unit disk bundle of $(L^*,h^*)$.

\begin{proof}[Proof of Theorem~\ref{Thm main}]
Proposition~\ref{Prop functions} gives $\cO(D)=\bC$ and shows that $D$ is not holomorphically convex. Since both $L\otimes K_C$ and $L^2\otimes K_C$ are very ample, Proposition~\ref{Prop positive} shows that the Bergman metric of $D$ is well defined and that its Bergman space separates points. Moreover, by Proposition~\ref{Prop complete}, $D$ satisfies Kobayashi's condition~\eqref{Eq condition C} and hence its Bergman metric is complete.
\end{proof}

\begin{rmk}\label{Rmk products}
By taking products of $D$ with polydisks, we readily obtain counterexamples to both questions in Question~\ref{Q Kobayashi} in every complex dimension $n\geq 2$. Indeed, for $n>2$, put $m=n-2$. By Proposition~\ref{Prop functions}, every holomorphic function on $D\times\bD^m$ is constant on each slice $D\times\{\zeta\}$. Thus the holomorphic hull of any point contains the entire slice through that point, which is closed and noncompact. Hence $D\times\bD^m$ is not holomorphically convex. On the other hand, the Bergman metric of $D\times\bD^m$ is the product of the complete Bergman metrics of the two factors and is therefore complete. Moreover, $D\times\bD^m$ satisfies Kobayashi's condition~\eqref{Eq condition C} and its Bergman space separates points. We omit the details, as the same product argument will be given in the proof of Theorem~\ref{Thm weak} in \S~\ref{Sec surface}.

Note, however, that all these examples are weakly pseudoconvex. Indeed, by Remark~\ref{Rmk Levi flat}, $D$ is weakly pseudoconvex, and the sum of smooth plurisubharmonic exhaustion functions on the two factors gives such a function on their product. Thus these examples do not answer Question~\ref{Q weak}.
\end{rmk}

To answer Question~\ref{Q weak}, we give a different construction in the next section.

\section{The second construction and proof of Theorem~\ref{Thm weak}}\label{Sec surface}

As discussed in the introduction, our construction is motivated by a classical construction of Hirzebruch \cite[\S~2.2, pp.~204--205]{Hir} in his study of the resolution of cusp singularities of Hilbert modular surfaces (see also \cite[Appendix~A.1]{GR}). By gluing together infinitely many copies of $\bC^2$ indexed by $\mathbb Z$, Hirzebruch constructed a complex surface containing an infinite chain of compact rational curves $E_j$ with prescribed self-intersection numbers $E_j^2=-b_j$, where $b_j\geq 2$ are integers (see the lemma in \cite[\S~2.2, p.~205]{Hir}). Since the union of these curves is closed and noncompact, the presence of such a chain immediately rules out the existence of a plurisubharmonic exhaustion function. Motivated by this observation, we adapt Hirzebruch's construction by gluing together infinitely many bidisks (instead of copies of $\bC^2$) indexed by the nonnegative integers and taking $b_j=3$ for every $j\geq 0$
(see more discussion in Remark~\ref{Rmk Hirzebruch}).
The main step in the proof of Theorem~\ref{Thm weak} is the following proposition.

\begin{prop}\label{Prop surface main}
There exists a complex surface $X$ with a well-defined and complete Bergman metric whose Bergman space separates points and which admits no continuous plurisubharmonic exhaustion function. Moreover, $X$ satisfies Kobayashi's condition~\eqref{Eq condition C}.
\end{prop}

We will first construct the desired surface $X$ in \S~\ref{Sec gluing} and then study its Bergman space in \S~\ref{Sec forms}. In \S~\ref{Sec surface complete}, we will complete the proof of Proposition~\ref{Prop surface main} and use it to prove Theorem~\ref{Thm weak}.

\subsection{The construction of the surface}\label{Sec gluing}

Let $\bD$ be the unit disk in $\bC$ and $\mathbb T=\partial\bD$. For each $j\geq 0$, take a copy of $\bC^2$ with coordinates $(u_j,v_j)$ and set
\[
B_0=\overline{\bD}\times\bD \subset \bC_{(u_0, v_0)}^2,\qquad
B_j=(\overline{\bD}\times\overline{\bD})\setminus(\mathbb T\times\mathbb T) \subset \bC_{(u_j, v_j)}^2,\quad j\geq 1.
\]
For each $j\geq 0$, identify the face $\{|u_j|=1\}$ of $B_j$ with the face $\{|v_{j+1}|=1\}$ of $B_{j+1}$ by
\begin{equation}\label{Eq gluing}
(u_j,v_j)\sim (u_j^3v_j,1/u_j).
\end{equation}
Here the points on the left and right belong to $B_j$ and $B_{j+1}$, respectively. Denote by $X$ the quotient of the disjoint union of the $B_j$'s under the above identifications.

\begin{rmk}\label{Rmk Hirzebruch}
Note that Hirzebruch \cite[\S~2.2, pp.~204--205, (5)]{Hir} used the gluing maps $(u_j,v_j)\mapsto(u_j^{b_j}v_j,1/u_j)$, where $b_j\geq 2$ are integers, to glue together infinitely many copies of $\bC^2$ indexed by $\mathbb Z$. More precisely, he identified the open subset $\{u_j\ne 0\}$ of the $j$-th copy of $\bC^2$ with the open subset $\{v_{j+1}\ne 0\}$ of the $(j+1)$-st copy. 
In our construction, we glue together infinitely many bidisks along their faces and take $b_j=3$ for every $j\geq 0$. The choice of the exponent $3$ plays a crucial role in the existence of the Bergman metric on $X$ (see Remark~\ref{Rmk exponent}).
\end{rmk}

Before studying the Bergman metric, we establish some basic properties of $X$.

\begin{prop}\label{Prop surface}
The space $X$ admits the structure of a connected complex surface. Moreover, the $B_j$'s form a locally finite closed cover of $X$.
\end{prop}

\begin{proof}
Write $Y:=\bigsqcup_{k\geq 0}B_k$,  where $\bigsqcup$ denotes disjoint union.
Denote by $q: Y \to X$ the quotient map constructed above. For each $j\geq 0$, consider the biholomorphism
\[
F_j:\{(u_j,v_j)\in\bC^2:u_j\ne 0\}\to\{(u_{j+1},v_{j+1})\in\bC^2:v_{j+1}\ne 0\}
\]
given by
\[
F_j(u_j,v_j)=(u_j^3v_j,1/u_j).
\]
Its inverse is given by
\[
F_j^{-1}(u_{j+1},v_{j+1})=(1/v_{j+1},u_{j+1}v_{j+1}^3).
\]
Note that the restriction of $F_j$ to the face $\{|u_j|=1\}$ of $B_j$ is precisely the gluing map in \eqref{Eq gluing}.

One readily checks that $q$ is a closed map. Indeed, for a closed subset $F$ of $Y$, the set $q^{-1}(q(F))\cap B_j$ is closed in $B_j$ for every $j\geq 0$, since the gluing maps are homeomorphisms between closed faces. Thus $q(F)$ is closed in $X$ by the definition of the quotient topology. For distinct points $x,y\in X$, the fibers $q^{-1}(x)$ and $q^{-1}(y)$ are disjoint finite subsets of the Hausdorff space $Y$, so they have disjoint open neighborhoods $U$ and $V$, respectively. Since $q$ is closed, $X\setminus q(Y\setminus U)$ and $X\setminus q(Y\setminus V)$ are open neighborhoods of $x$ and $y$, respectively. These neighborhoods are disjoint, since a fiber cannot lie entirely in both $U$ and $V$. Thus $X$ is Hausdorff.

The restriction of $q$ to each $B_j$ is a homeomorphism onto its image, since it is continuous, one-to-one and closed. We shall henceforth identify $B_j$ with its image under $q$, which is closed in $X$.

We next introduce local complex coordinates on $X$. The interior $B_j^\circ=\bD^2$ of each piece is open in $X$, and we equip it with the usual complex coordinates $(u_j,v_j)$. It remains to give local coordinates along the common faces.

Fix a point $p$ on the common face of $B_j$ and $B_{j+1}$. Write $p=q(a,b)$, where $(a,b)\in B_j$ with $|a|=1$ and $|b|<1$. Choose a sufficiently small open bidisk $P$ centered at $(a,b)$ in $\bC^2$ such that $u\ne 0$, $|v|<1$ and $|u^3v|<1$ on $P$. We define a map $\Phi:P\to X$ by
\[
\Phi(u,v)=
\begin{cases}
q(u,v), & |u|\leq 1,\\
q(F_j(u,v)), & |u|\geq 1,
\end{cases}
\]
where $(u,v)$ in the first line is regarded as a point in $B_j$ and $F_j(u,v)$ in the second line as a point in $B_{j+1}$. Note that when $|u|>1$, we have $|1/u|<1$ and $|u^3v|<1$, so that $F_j(u,v)$ indeed belongs to $B_{j+1}^\circ$. When $|u|=1$, the gluing in \eqref{Eq gluing} identifies $(u,v)\in B_j$ with $F_j(u,v)\in B_{j+1}$, so $q(u,v)=q(F_j(u,v))$. Thus $\Phi$ is well defined. Since $q$ and $F_j$ are continuous, $\Phi$ is continuous on each of the two closed subsets $P\cap\{|u|\leq 1\}$ and $P\cap\{|u|\geq 1\}$ of $P$, and hence is continuous on $P$.

Set $W:=\Phi(P)$. We claim that $W$ is an open neighborhood of $p$ in $X$ and that $\Phi:P\to W$ is a homeomorphism. Indeed, by our choice of $P$, if $(u,v)\in P$ and $F_j(u,v)\in B_{j+1}$, then $|u|\geq 1$. As a result,
\[
q^{-1}(W)=(P\cap B_j)\sqcup(F_j(P)\cap B_{j+1}).
\]
The two sets on the right-hand side are relatively open in $B_j$ and $B_{j+1}$, respectively. Thus $q^{-1}(W)$ is open in $\bigsqcup_{k\geq 0}B_k$, which, by the definition of the quotient topology, implies that $W$ is open in $X$. Moreover, $\Phi$ is one-to-one and its inverse is given by
\begin{equation}\label{Eq common coordinates}
\Phi^{-1}=
\begin{cases}
(u_j,v_j), & \text{on }W\cap B_j,\\
(1/v_{j+1},u_{j+1}v_{j+1}^3), & \text{on }W\cap B_{j+1}.
\end{cases}
\end{equation}
The two expressions agree on the common face by \eqref{Eq gluing}. Since $W\cap B_j$ and $W\cap B_{j+1}$ are closed in $W$ and $\Phi^{-1}$ is continuous on each of them, it follows that $\Phi^{-1}$ is continuous on $W$. This proves the claim.

We take \eqref{Eq common coordinates} as local complex coordinates near $p$. Denote these coordinates by $(u,v)$. In these coordinates, the portions of $W$ in $B_j^\circ$ and $B_{j+1}^\circ$ correspond to the portions of $P$ where $|u|<1$ and $|u|>1$, respectively. In particular, $p$ is an interior point of $X$. Note that $(u_j,v_j)=(u,v)$ on $W\cap B_j^\circ$ and $(u_{j+1},v_{j+1})=(u^3v,1/u)$ on $W\cap B_{j+1}^\circ$. Thus the new coordinates are holomorphically compatible with the original coordinates on both pieces. Moreover, the coordinates introduced near different points of the same common face agree wherever they are both defined.

Each common face can be covered by countably many of the open sets $W$ constructed above. Together with the $B_j^\circ$'s, these give a countable open cover of $X$ by second countable spaces. Thus $X$ is second countable and hence is a complex surface. Clearly, $X$ is connected, since each $B_j$ is connected and $B_j\cap B_{j+1}\ne\emptyset$ for every $j\geq 0$. Moreover, the $B_j$'s form a locally finite cover of $X$, since every point of $X$ admits an open neighborhood meeting at most two consecutive pieces.
\end{proof}

\begin{rmk}\label{Rmk ambient}
Note $X$ can be realized as a domain in a larger complex surface. For that, we simply replace $B_0$ by $B_0\cup(\bD\times\bC)$ and keep all the identifications in \eqref{Eq gluing} unchanged. The boundary of $X$ in the resulting surface is precisely $\{|u_0|<1,\ |v_0|=1\}$, which is real analytic, Levi flat and noncompact. In particular, $X$ is not relatively compact in this ambient surface.
\end{rmk}

We next explain why $X$ admits no continuous plurisubharmonic exhaustion function. For each $j\geq 0$, write $E_j$ for the union in $X$ of the two closed disks
\[
\{(u_j,0):|u_j|\leq 1\}\subset B_j,\qquad
\{(0,v_{j+1}):|v_{j+1}|\leq 1\}\subset B_{j+1}.
\]
By \eqref{Eq gluing}, the boundary circles of the two disks are identified by $v_{j+1}=1/u_j$. Thus $E_j$ is compact and is biholomorphic to $\mathbb P^1$. Indeed, define a map $f:E_j\to\mathbb P^1=\bC\cup\{\infty\}$ by
\[
f=
\begin{cases}
u_j, & \text{on the first disk},\\
1/v_{j+1}, & \text{on the second disk},
\end{cases}
\]
where $1/0=\infty$. The two expressions agree on the common circle by \eqref{Eq gluing}, and $f$ maps the two disks onto the two closed hemispheres of $\mathbb P^1$. Near the common circle, $E_j$ is defined by $v=0$ in the local coordinates $(u,v)$ on $X$ given by \eqref{Eq common coordinates}. In these coordinates, $f(u,0)=u$. Thus $f$ is a biholomorphism from $E_j$ to $\mathbb P^1$. Moreover, $E_j$ and $E_{j+1}$ intersect precisely at the origin of $B_{j+1}$, where they are given by $u_{j+1}=0$ and $v_{j+1}=0$, respectively.

\begin{prop}\label{Prop chain}
The set $E=\bigcup_{j\geq 0}E_j$ is closed and noncompact in $X$. Every continuous plurisubharmonic function on $X$ is constant on $E$.
\end{prop}

\begin{proof}
Let $p\in X\setminus E$. By the local finiteness of the cover $\{B_j\}$, we can pick an open neighborhood $U$ of $p$ meeting only finitely many of the $E_j$'s, say $E_{j_1},\ldots,E_{j_k}$. Since each of these curves is compact and hence closed in $X$, the set $U\setminus\bigcup_{\ell=1}^k E_{j_\ell}$ is an open neighborhood of $p$ disjoint from $E$. This shows $E$ is closed in $X$. Moreover, every compact subset of $X$ can be covered by finitely many open sets, each of which meets at most two consecutive pieces $B_j$. It thus intersects only finitely many of the curves $E_j$. Thus $E$ cannot be compact.

Now let $\varphi$ be a continuous plurisubharmonic function on $X$. Its restriction to each $E_j\simeq\mathbb P^1$ is subharmonic and hence constant by the maximum principle. Since $E_j\cap E_{j+1}\ne\emptyset$ for every $j\geq 0$, these constants must all agree. This proves the proposition.
\end{proof}

\subsection{Holomorphic functions and square-integrable two-forms}\label{Sec forms}

As in \S~\ref{Sec gluing}, write $(u_j,v_j)$ for the coordinates of $B_j$. By \eqref{Eq common coordinates}, these coordinates extend holomorphically across each face of $B_j$. Indeed, near the common face of $B_j$ and $B_{j+1}$, we have $(u_j,v_j)=(u,v)$ in the local coordinates $(u,v)$ given by \eqref{Eq common coordinates}. Near the common face of $B_{j-1}$ and $B_j$ ($j\geq 1$), applying \eqref{Eq common coordinates} with $j$ replaced by $j-1$, we have $(u_j,v_j)=(u^3v,1/u)$, where $u\ne 0$. In these coordinates, define
\[
h_j:=u_jv_j,\qquad \omega_j:=du_j\wedge dv_j.
\]
They are both defined in a neighborhood of $B_j$ in $X$. Recall from \eqref{Eq inner product} that $\|\alpha\|_X^2=\int_X\alpha\wedge\bar\alpha$ for $\alpha\in A^2_{(2,0)}(X)$.

\begin{prop}\label{Prop extensions}
For each $j\geq 0$, the following assertions hold.
\begin{enumerate}
\item[(i)] The coordinate function $u_j$ extends holomorphically to a neighborhood of $\bigcup_{k=0}^j B_k$, and $v_j$ extends holomorphically to a neighborhood of $\bigcup_{k=j}^{\infty}B_k$.
\item[(ii)] The function $h_j$ and the two-form $\omega_j$ extend holomorphically to $X$.
\end{enumerate}
With the same notation for the extensions, we have
\begin{equation}\label{Eq function bound}
|v_0|<1,\qquad |h_j|\leq |h_k|<1\quad\text{on }B_k,\qquad \forall j,k\geq 0,
\end{equation}
and
\begin{equation}\label{Eq surface norm}
\int_{B_k}\omega_j\wedge\overline{\omega_j}\leq 4\pi^2\,2^{-|j-k|},\qquad
\|\omega_j\|_X^2\leq 12\pi^2,\qquad \forall j,k\geq 0.
\end{equation}
In particular, $v_0$ and all $h_j$, $j\geq 0$, define holomorphic maps from $X$ to $\bD$.
\end{prop}

\begin{proof}
By \eqref{Eq common coordinates}, in the common coordinate chart $(u,v)$ near the face shared by $B_i$ and $B_{i+1}$, the extended coordinates are
\[
(u_i,v_i)=(u,v),\qquad (u_{i+1},v_{i+1})=(u^3v,1/u).
\]
This implies that the identities in the first line of \eqref{Eq recursion} hold on a neighborhood of this face. Similarly, in the common coordinate chart $(u,v)$ near the face shared by $B_{i-1}$ and $B_i$, we have $(u_{i-1},v_{i-1})=(u,v)$ and $(u_i,v_i)=(u^3v,1/u)$, which shows that the identities in the second line of \eqref{Eq recursion} hold on a neighborhood of that face.
\begin{equation}\label{Eq recursion}
\begin{aligned}
u_{i+1}&=u_i^2h_i,& h_{i+1}&=u_ih_i,& \omega_{i+1}&=u_i\omega_i, & i&\geq 0,\\
v_{i-1}&=v_i^2h_i,& h_{i-1}&=v_ih_i,& \omega_{i-1}&=v_i\omega_i, & i&\geq 1.
\end{aligned}
\end{equation}
The identities for the two-forms follow by computing the complex Jacobian determinants. For instance,
\[
\omega_{i+1}=du_{i+1}\wedge dv_{i+1}
=d(u_i^3v_i)\wedge d(1/u_i)
=u_i\,du_i\wedge dv_i=u_i\omega_i.
\]

Fix $j\geq 0$. We first extend $u_j,h_j$ and $\omega_j$ holomorphically to a neighborhood of $\bigcup_{k=0}^j B_k$. Since the case $j=0$ is trivial, we may assume $j\geq 1$. By the first line of \eqref{Eq recursion}, we have
\[
u_j=u_{j-1}^2h_{j-1},\qquad h_j=u_{j-1}h_{j-1},\qquad \omega_j=u_{j-1}\omega_{j-1}
\]
near the common face of $B_{j-1}$ and $B_j$. Since the right-hand sides are holomorphic in a neighborhood of $B_{j-1}$, they give the desired extensions to a neighborhood of $B_{j-1}$. To further extend $u_j,h_j$ and $\omega_j$ when $j\geq 2$, we similarly apply the first line of \eqref{Eq recursion} with $i=j-2$ to extend $u_{j-1},h_{j-1}$ and $\omega_{j-1}$ holomorphically to a neighborhood of $B_{j-2}$. Substituting these extensions into the above identities then gives holomorphic extensions of $u_j,h_j$ and $\omega_j$ to the same neighborhood. Repeating this argument, we obtain the desired extensions to a neighborhood of $\bigcup_{k=0}^j B_k$.

Similarly, using the second line of \eqref{Eq recursion} successively for $i=j+1,j+2,\ldots$, we extend $v_j,h_j$ and $\omega_j$ holomorphically to a neighborhood of $\bigcup_{k=j}^\infty B_k$. In particular, both $h_j$ and $\omega_j$ extend holomorphically to $X$. This proves (i) and (ii). We continue to use the same notation for these extensions. By construction (or analyticity), the identities in the first line of \eqref{Eq recursion} now hold on $B_k$ for every $0\leq k\leq i$, while those in the second line hold on $B_k$ for every $k\geq i\geq 1$.

We next establish \eqref{Eq function bound}. Fix $k\geq 0$. Recall that on $B_k$ we have $|u_k|,|v_k|\leq 1$ and $|h_k|<1$, since the two coordinates cannot both have modulus one. We claim that
\begin{equation}\label{Eq forward}
|u_{k+\ell}|\leq |u_k|^{2^\ell}\leq 1,\qquad |h_{k+\ell}|\leq |h_k|<1
\quad\text{on }B_k,\qquad \ell\geq 0.
\end{equation}
We prove the two inequalities simultaneously by induction on $\ell$. The case $\ell=0$ is clear. Assuming \eqref{Eq forward} holds for some $\ell\geq 0$, by the first line of \eqref{Eq recursion} we have on $B_k$
\[
\begin{aligned}
|u_{k+\ell+1}|&=|u_{k+\ell}|^2|h_{k+\ell}|
\leq |u_k|^{2^{\ell+1}},\\
|h_{k+\ell+1}|&=|u_{k+\ell}||h_{k+\ell}|
\leq |h_k|.
\end{aligned}
\]
This proves \eqref{Eq forward} for all $\ell\geq 0$. Similarly, using the second line of \eqref{Eq recursion}, we obtain
\begin{equation}\label{Eq backward}
|v_{k-\ell}|\leq |v_k|^{2^\ell}\leq 1,\qquad |h_{k-\ell}|\leq |h_k|<1
\quad\text{on }B_k,\qquad 0\leq\ell\leq k.
\end{equation}
Combining \eqref{Eq forward} and \eqref{Eq backward} yields the second part of \eqref{Eq function bound}. Moreover, for $k\geq 1$, taking $\ell=k-1$ in \eqref{Eq backward} gives $|v_1|\leq 1$ and $|h_1|<1$ on $B_k$. Thus, by the second line of \eqref{Eq recursion} with $i=1$, we have on $B_k$
\[
|v_0|=|v_1|^2|h_1|<1.
\]
Since $|v_0|<1$ on $B_0$ by definition, we conclude that $|v_0|<1$ on $X$. This finishes the proof of \eqref{Eq function bound}.

It remains to prove \eqref{Eq surface norm}. Fix $j\geq 0$. Since $\omega_k=du_k\wedge dv_k$ is nowhere vanishing on $B_k$, we can write $\omega_j=(\omega_j/\omega_k)\omega_k$ near $B_k$, where $\omega_j/\omega_k$ is a holomorphic function. For $k<j$, by repeatedly applying \eqref{Eq recursion} and using \eqref{Eq forward}, we have on $B_k$
\begin{equation}\label{Eq forward ratio}
\left|\frac{\omega_j}{\omega_k}\right|
=\prod_{i=k}^{j-1}|u_i|
\leq |u_k|^{\sum_{\ell=0}^{j-k-1}2^\ell}
=|u_k|^{2^{j-k}-1}.
\end{equation}
Similarly, for $k>j$, by \eqref{Eq recursion} and \eqref{Eq backward}, we have on $B_k$
\begin{equation}\label{Eq backward ratio}
\left|\frac{\omega_j}{\omega_k}\right|
=\prod_{i=j+1}^{k}|v_i|
\leq |v_k|^{\sum_{\ell=0}^{k-j-1}2^\ell}
=|v_k|^{2^{k-j}-1}.
\end{equation}

Write $dA$ for the Euclidean area form on $\bC$. Since $\omega_k\wedge\overline{\omega_k}=4\,dA(u_k)\wedge dA(v_k)$, for $k\leq j$ we obtain
\[
\begin{aligned}
\int_{B_k}\omega_j\wedge\overline{\omega_j}
&=4\int_{\bD^2}\left|\frac{\omega_j}{\omega_k}\right|^2
\,dA(u_k)\wedge dA(v_k)\\
&\leq 4\pi\int_{\bD}|u_k|^{2(2^{j-k}-1)}\,dA(u_k)
=\frac{4\pi^2}{2^{j-k}}.
\end{aligned}
\]
For $k>j$, integrating in $v_k$ instead gives the bound $4\pi^2/2^{k-j}$. Finally, since the common faces have measure zero, summing over $k$ yields
\[
\|\omega_j\|_X^2
\leq 4\pi^2\sum_{k=0}^\infty 2^{-|j-k|}
\leq 4\pi^2\left(1+2\sum_{\ell=1}^\infty 2^{-\ell}\right)
=12\pi^2.
\]
This completes the proof.
\end{proof}

\begin{rmk}\label{Rmk zero set}
Note that $E$ is precisely the zero set of $v_0$ on $X$. Indeed, this is clear on $B_0$. For $k\geq 1$, repeated application of the second line of \eqref{Eq recursion} shows that on $B_k$, $v_0$ is a monomial in $u_k,v_k$ with both exponents positive. Thus its zero set in $B_k$ is the union of the two coordinate axes, which is exactly $E\cap B_k$. Consequently, $|v_0|^2$ is a nonconstant smooth plurisubharmonic function on $X$ which vanishes on $E$.
\end{rmk}

We next apply Proposition~\ref{Prop extensions} to prove the following.

\begin{prop}\label{Prop surface positive}
The Bergman metric of $X$ is well defined and its Bergman space $A^2_{(2,0)}(X)$ separates points.
\end{prop}

\begin{proof}
Fix any $p\in X$ and pick $j\geq 0$ such that $p\in B_j$. By Proposition~\ref{Prop extensions}, $\omega_j\in A^2_{(2,0)}(X)$ and $\omega_j(p)\ne0$. Thus $A^2_{(2,0)}(X)$ is base point free.

We next verify that $A^2_{(2,0)}(X)$ separates holomorphic directions at $p$. Recall from \eqref{Eq recursion} that $u_j\omega_j=\omega_{j+1}$ on a neighborhood of $B_j$ in $X$. Similarly, if $j\geq 1$, then $v_j\omega_j=\omega_{j-1}$ on the same neighborhood. If $j=0$, then $v_0\omega_0\in A^2_{(2,0)}(X)$ since $|v_0|<1$ on $X$. It follows that the two forms
\begin{equation}\label{Eq separating forms}
(u_j-u_j(p))\omega_j,\qquad (v_j-v_j(p))\omega_j
\end{equation}
extend to elements of $A^2_{(2,0)}(X)$. Both vanish at $p$ and the differentials of their local coefficients are $du_j$ and $dv_j$, respectively. Thus for any nonzero $V\in T^{1,0}_pX$, at least one of the two coefficients has nonzero derivative along $V$. It follows that the Bergman metric of $X$ is well defined by \S~\ref{Sec Bergman}.

It remains to verify point separation in the sense of Definition~\ref{Def Bergman separation}. Let $p,q$ be two distinct points of $X$. Choose $j$ and $k$ to be the largest indices for which $p\in B_j$ and $q\in B_k$, respectively. If $j=k$, at least one of the two forms in \eqref{Eq separating forms} is nonzero at $q$, while both vanish at $p$.

Suppose $j\ne k$. By our choice of $j$ and $k$, we have $|u_j(p)|<1$ and $|u_k(q)|<1$. Indeed, if $|u_j(p)|=1$, then $p\in B_{j+1}$ by \eqref{Eq gluing}, contradicting the maximality of $j$. The same argument applies to $q$. We claim that
\[
\left|\frac{\omega_k}{\omega_j}(p)\frac{\omega_j}{\omega_k}(q)\right|<1.
\]
Indeed, if $j<k$, by applying \eqref{Eq forward ratio} and \eqref{Eq backward ratio} at $p$ and $q$, respectively, we obtain
\[
\left|\frac{\omega_k}{\omega_j}(p)\right|
\leq |u_j(p)|^{2^{k-j}-1}<1,\qquad
\left|\frac{\omega_j}{\omega_k}(q)\right|
\leq |v_k(q)|^{2^{k-j}-1}\leq 1.
\]
The case $k<j$ follows similarly by applying \eqref{Eq backward ratio} at $p$ and \eqref{Eq forward ratio} at $q$. This proves the claim. 

Set $c=(\omega_k/\omega_j)(p)$. Then $\omega_k-c\omega_j$ vanishes at $p$ and is nonzero at $q$, since
\[
(\omega_k-c\omega_j)(q)
=\left(1-c\,\frac{\omega_j}{\omega_k}(q)\right)\omega_k(q)\ne 0.
\]
This completes the proof.
\end{proof}

\begin{rmk}\label{Rmk exponent}
We briefly explain the choice of the exponent $3$ in \eqref{Eq gluing}. Suppose more generally that we replace \eqref{Eq gluing} by
\[
(u_j,v_j)\sim(u_j^m v_j,1/u_j),
\]
where $m$ is an integer. Denote the resulting complex surface by $X_m$. A direct computation gives
\begin{equation}\label{Eq omega transition}
\omega_{j+1}=u_j^{m-2}\omega_j,
\end{equation}
where $\omega_j=du_j\wedge dv_j$. Denote by $K_{X_m}$ the canonical bundle of $X_m$ in this remark. Since the two coordinates $u_j$ and $v_{j+1}$ on $E_j\simeq\mathbb P^1$ are related by $v_{j+1}=1/u_j$, the above transition formula for the local holomorphic frames of $K_{X_m}$ gives
\[
K_{X_m}|_{E_j}\simeq\cO_{\mathbb P^1}(m-2).
\]
Note that for the Bergman metric of $X_m$ to be well defined, its Bergman space must separate holomorphic directions. In particular, for any $p\in E_j$, by considering a nonzero tangent vector to $E_j$ at $p$, we see that $K_{X_m}|_{E_j}$ must admit a nonzero holomorphic section vanishing at $p$. It follows that $m-2>0$. Thus $3$ is the smallest integer $m$ for which the Bergman metric of $X_m$ can be well defined. Moreover, when $m=3$, the quotients $\omega_{j+1}/\omega_j$ and $\omega_{j-1}/\omega_j$ give precisely the two coordinate functions $u_j$ and $v_j$ for $j\geq 1$, a fact used in the proof of Proposition~\ref{Prop surface positive}.

For the convenience of the reader, we briefly prove that when $m\leq 2$, the Bergman kernel of $X_m$ vanishes identically on $E$. When $m \leq 1$, this follows immediately from the fact that $\cO_{\mathbb P^1}(m-2)$ admits no nonzero holomorphic sections.
In the case $m=2$, by \eqref{Eq omega transition}  we have $\omega_{j+1}=\omega_j$ near the common face of $B_j$ and $B_{j+1}$ for every $j\geq 0$.
Thus the $\omega_j$'s give rise to a nowhere vanishing holomorphic two-form $\omega$ on $X_2$. Consequently, every square-integrable holomorphic two-form $\alpha$ on $X_2$ can be written as $\alpha=f\omega$ for some holomorphic function $f$ on $X_2$. By the maximum principle, $f$ is constant on $E$, say $f|_E=c$. Since the origin of each $B_j$ belongs to $E$, the submean inequality gives
\[
\int_{B_j^\circ}\alpha\wedge\overline{\alpha}
=4\int_{\bD^2}|f(u_j,v_j)|^2\,dV
\geq 4\pi^2|c|^2,
\]
where $dV$ denotes the Euclidean volume form on $\bC^2$. Since $\alpha$ is square integrable over the infinite union $\bigcup_{j=0}^{\infty}B_j$, we conclude that $c=0$. Thus every square-integrable holomorphic two-form on $X_2$ vanishes on $E$, as claimed.
\end{rmk}

\subsection{Completeness of the Bergman metric and proof of Theorem~2}\label{Sec surface complete}

We first establish the following estimate for the local coefficients of a square-integrable holomorphic two-form on $X$.

\begin{lemma}\label{Lem coefficient decay}
Let $\alpha\in A^2_{(2,0)}(X)$ and write $\alpha=a_j\omega_j$ on a neighborhood of $B_j$ in $X$. Then
\begin{equation}\label{Eq coefficient decay}
\sup_{\substack{p\in B_j\\ \min\{|u_j(p)|,|v_j(p)|\}\leq 1/16}}
|a_j(p)|\longrightarrow 0
\quad\text{as }j\to\infty.
\end{equation}
\end{lemma}

\begin{proof}
For simplicity, we shall write $a_j(u,v)$ for $a_j(p)$ if $p\in B_j$ and $(u_j(p),v_j(p))=(u,v)$.

For each $j\geq 0$, set
\[
M_j=\sup\{|a_j(p)|:p\in B_j,\ |u_j(p)|,|v_j(p)|\leq 1/2\}.
\]
By the submean inequality on the bidisk, we have
\[
M_j^2\leq C\int_{B_j}\alpha\wedge\bar\alpha,
\]
where $C>0$ is independent of $j$. Since the $B_j$'s intersect only along sets of measure zero, we have
\[
\sum_{j=0}^\infty\int_{B_j}\alpha\wedge\bar\alpha
=\|\alpha\|_X^2<\infty.
\]
Consequently, $M_j\to 0$ as $j\to\infty$.

Fix $j\geq 1$ and let $p\in B_j$ with $(u_j(p),v_j(p))=(a,b)$. Suppose first that $|b|\leq 1/16$. We claim that $|a_j(p)|\leq 2M_{j+1}$. To see this, define a function $g$ on the disk $\{|\zeta|<\sqrt[3]{16}\}$ in $\bC$ by
\[
g(\zeta)=
\begin{cases}
a_j(\zeta,b),&|\zeta|\leq 1,\\
\zeta\,a_{j+1}(\zeta^3b,1/\zeta),&1\leq|\zeta|<\sqrt[3]{16}.
\end{cases}
\]
Note that when $1\leq|\zeta|<\sqrt[3]{16}$, we have $|\zeta^3b|<1$ and $|1/\zeta|\leq 1$, so that $(\zeta^3b,1/\zeta)\in B_{j+1}$. Moreover, near the common face of $B_j$ and $B_{j+1}$, we have
\[
a_j\omega_j=\alpha=a_{j+1}\omega_{j+1}
=u_ja_{j+1}\omega_j.
\]
Thus $a_j=u_ja_{j+1}$ near the common face. It follows from \eqref{Eq common coordinates} that the two expressions defining $g$ agree when $|\zeta|=1$ and give a holomorphic function across the unit circle. Hence $g$ is holomorphic on $\{|\zeta|<\sqrt[3]{16}\}$.

When $|\zeta|=2$, we have $|\zeta^3b|\leq 1/2$ and $|1/\zeta|=1/2$. Thus, by the definition of $M_{j+1}$,
\[
|g(\zeta)|=2|a_{j+1}(\zeta^3b,1/\zeta)|\leq 2M_{j+1}.
\]
Since $2<\sqrt[3]{16}$, the maximum modulus principle gives
\[
|a_j(p)|=|g(a)|\leq\max_{|\zeta|=2}|g(\zeta)|
\leq 2M_{j+1}.
\]
This proves the claim.

Suppose now that $|a|\leq 1/16$. Similarly, using \eqref{Eq common coordinates} with $j$ replaced by $j-1$ and the identity $a_j=v_ja_{j-1}$ near the common face of $B_{j-1}$ and $B_j$, we see that the function
\[
g(\zeta)=
\begin{cases}
a_j(a,\zeta),&|\zeta|\leq 1,\\
\zeta\,a_{j-1}(1/\zeta,a\zeta^3),&1\leq|\zeta|<\sqrt[3]{16},
\end{cases}
\]
is holomorphic on $\{|\zeta|<\sqrt[3]{16}\}$. Applying the maximum modulus principle as above, we obtain
\[
|a_j(p)|=|g(b)|\leq\max_{|\zeta|=2}|g(\zeta)|\leq 2M_{j-1}.
\]
Combining the above two cases, we conclude that
\[
\sup_{\substack{p\in B_j\\ \min\{|u_j(p)|,|v_j(p)|\}\leq 1/16}}
|a_j(p)|\leq 2\max\{M_{j-1},M_{j+1}\}\longrightarrow 0
\quad\text{as }j\to\infty.
\]
This proves the lemma.
\end{proof}

\begin{prop}\label{Prop surface complete}
For every $\alpha\in A^2_{(2,0)}(X)$ and every sequence $(p_\nu)$ leaving every compact subset of $X$, we have $R_\alpha(p_\nu)\to 0$. In particular, $X$ satisfies Kobayashi's condition~\eqref{Eq condition C} and its Bergman metric is complete.
\end{prop}

\begin{proof}
Fix any $\alpha\in A^2_{(2,0)}(X)$ and let $(p_\nu)$ be a sequence leaving every compact subset of $X$. Suppose, on the contrary, that $R_\alpha(p_\nu)$ does not tend to zero. Passing to a subsequence if necessary, we may assume that for some $\varepsilon>0$,
\begin{equation}\label{Eq contradiction}
R_\alpha(p_\nu)\geq\varepsilon\qquad\text{for every }\nu.
\end{equation}
For each $\nu$, pick $j_\nu\geq 0$ such that $p_\nu\in B_{j_\nu}$. Passing to a further subsequence, we may assume that either $j_\nu=j$ for some fixed $j\geq 0$ or $j_\nu\to\infty$.

\medskip
\noindent{\bf Case 1.} $j_\nu=j$ for every $\nu$.

Set $f=v_0$ if $j=0$ and $f=h_j$ if $j\geq 1$. By Proposition~\ref{Prop extensions}, $f$ is a holomorphic map from $X$ to $\bD$. Note that for every $0<r<1$, the set
\[
\{p\in B_j:|f(p)|\leq r\}
\]
is compact in $X$. Since $(p_\nu)$ leaves every compact subset of $X$, we have $|f(p_\nu)|\to 1$.

For any positive integer $m$, clearly $f^m\alpha\in A^2_{(2,0)}(X)$. By \eqref{Eq contradiction} and \eqref{Eq extremal}, we have
\[
\varepsilon|f(p_\nu)|^{2m}
\leq |f(p_\nu)|^{2m}R_\alpha(p_\nu)
=R_{f^m\alpha}(p_\nu)
\leq\|f^m\alpha\|_X^2.
\]
Letting $\nu\to\infty$, we obtain $\varepsilon\leq\|f^m\alpha\|_X^2$ for every $m$. On the other hand, since $|f|<1$ on $X$, by the dominated convergence theorem,
\[
\|f^m\alpha\|_X^2
=\int_X|f|^{2m}\alpha\wedge\bar\alpha\longrightarrow 0
\quad\text{as }m\to\infty,
\]
a contradiction.

\medskip
\noindent{\bf Case 2.} $j_\nu\to\infty$.

We first observe that $h_j\to 0$ pointwise on $X$ as $j\to\infty$. Indeed, fix any $p\in B_k$. By \eqref{Eq recursion} and \eqref{Eq forward}, we have
\[
|u_{k+1}(p)|=|u_k(p)|^2|h_k(p)|<1,\qquad
|u_{i+1}(p)|\leq |u_i(p)|^2,\quad i\geq k.
\]
It follows that $u_i(p)\to 0$ as $i\to\infty$. Since $|h_{i+1}(p)|=|u_i(p)h_i(p)|\leq |u_i(p)|$, we also have $h_i(p)\to 0$ as $i\to\infty$.

Recall from Proposition~\ref{Prop extensions} that $|h_j|<1$ on $X$ for every $j\geq 0$. Thus, by the dominated convergence theorem,
\[
\|h_j\alpha\|_X^2
=\int_X|h_j|^2\alpha\wedge\bar\alpha\longrightarrow 0
\quad\text{as }j\to\infty.
\]
Applying \eqref{Eq contradiction} and \eqref{Eq extremal} again, we obtain
\[
\varepsilon|h_{j_\nu}(p_\nu)|^2
\leq |h_{j_\nu}(p_\nu)|^2R_\alpha(p_\nu)
=R_{h_{j_\nu}\alpha}(p_\nu)
\leq\|h_{j_\nu}\alpha\|_X^2\longrightarrow 0.
\]
Consequently,
\[
|u_{j_\nu}(p_\nu)v_{j_\nu}(p_\nu)|
=|h_{j_\nu}(p_\nu)|\longrightarrow 0.
\]
In particular, $\min\{|u_{j_\nu}(p_\nu)|,|v_{j_\nu}(p_\nu)|\}\leq 1/16$ for all sufficiently large $\nu$.

As in Lemma~\ref{Lem coefficient decay}, write $\alpha=a_j\omega_j$ on a neighborhood of $B_j$ in $X$. By \eqref{Eq coefficient decay}, we have $a_{j_\nu}(p_\nu)\to 0$. It now follows from \eqref{Eq extremal} and \eqref{Eq surface norm} that
\[
\begin{aligned}
R_\alpha(p_\nu)
&=|a_{j_\nu}(p_\nu)|^2R_{\omega_{j_\nu}}(p_\nu)\\
&\leq |a_{j_\nu}(p_\nu)|^2\|\omega_{j_\nu}\|_X^2
\leq 12\pi^2|a_{j_\nu}(p_\nu)|^2\longrightarrow 0,
\end{aligned}
\]
which again contradicts \eqref{Eq contradiction}.

This proves the desired convergence along the full sequence. By Proposition~\ref{Prop surface positive} and Kobayashi's criterion (Proposition~\ref{Prop Kobayashi}), the Bergman metric of $X$ is complete.
\end{proof}

\begin{proof}[Proof of Proposition~\ref{Prop surface main}]
Let $X$ and $E$ be as in \S~\ref{Sec gluing}. By Propositions~\ref{Prop surface positive} and~\ref{Prop surface complete}, the Bergman metric of $X$ is well defined and complete, its Bergman space separates points and $X$ satisfies Kobayashi's condition~\eqref{Eq condition C}. Now let $\varphi$ be any continuous plurisubharmonic function on $X$. By Proposition~\ref{Prop chain}, $\varphi$ takes a constant value $c$ on $E$. Since $E$ is closed and noncompact in $X$ and $E\subset\{\varphi\leq c\}$, the latter set cannot be compact. This proves the proposition.
\end{proof}

\begin{proof}[Proof of Theorem~\ref{Thm weak}]
For $n=2$, the result follows from Proposition~\ref{Prop surface main} by taking $M=X$. For $n>2$, let $M=X\times\bD^{n-2}$, where $\bD^{n-2}$ is the unit polydisk in $\bC^{n-2}$. By the product formula for the Bergman metric, $M$ is Bergman complete. Moreover, since the Bergman spaces of both factors are base point free and separate points, the same is true of the Bergman space of $M$ by taking exterior products of forms.

It remains to verify Kobayashi's condition~\eqref{Eq condition C}. For $\alpha\in A^2_{(2,0)}(X)$ and $\beta=P(\zeta)\,d\zeta_1\wedge\cdots\wedge d\zeta_m$, where $P$ is a polynomial, the product formula for the Bergman kernel gives
\[
R_{\alpha\wedge\beta}(p,\zeta)=R_\alpha(p)R_\beta(\zeta)
=R_\alpha(p)(2\pi)^m|P(\zeta)|^2\prod_{j=1}^m(1-|\zeta_j|^2)^2.
\]
By Proposition~\ref{Prop surface complete}, $R_\alpha(p)\to 0$ as $p$ leaves every compact subset of $X$. Clearly, $R_\beta(\zeta)\to 0$ as $\zeta\to\partial\bD^m$. Note also that both $R_\alpha$ and $R_\beta$ are bounded. It then follows that $R_{\alpha\wedge\beta}(p,\zeta)\to 0$ as $(p,\zeta)$ leaves every compact subset of $M$. By the triangle inequality, the same conclusion holds for any finite sum of such forms. Since these finite sums are dense in $A^2_{(n,0)}(M)$, we can apply the same approximation argument as in the proof of Proposition~\ref{Prop complete} to conclude that $M$ satisfies condition~\eqref{Eq condition C}. More precisely, for any $\eta\in A^2_{(n,0)}(M)$ and any such finite sum $\gamma$, the extremal property of the Bergman kernel gives
\[
R_\eta^{1/2}\leq R_\gamma^{1/2}+R_{\eta-\gamma}^{1/2}
\leq R_\gamma^{1/2}+\|\eta-\gamma\|_M.
\]
Approximating $\eta$ by such finite sums, we conclude that $M$ satisfies condition~\eqref{Eq condition C}.

Finally, if $M$ admitted a continuous plurisubharmonic exhaustion function, its restriction to $X\times\{0\}$ would give a continuous plurisubharmonic exhaustion function on $X$, contradicting Proposition~\ref{Prop surface main}. In particular, $M$ is neither weakly pseudoconvex nor holomorphically convex (see \cite[Ch.~I, Theorem~6.14]{Dem}).
\end{proof}

\end{document}